\documentclass[11pt]{article}
\usepackage{geometry}
\usepackage{amsmath,amsthm,amssymb}
\usepackage{graphicx, color}
\newtheorem{definition}{Definition}[section]
\newtheorem{lemma}[definition]{Lemma}
\newtheorem{theorem}[definition]{Theorem}
\newtheorem{proposition}[definition]{Proposition}

\newtheorem{remark}[definition]{Remark}

\numberwithin{equation}{section}

\def\e{\varepsilon}

\def\R{\mathbb R}

\def\dxy{\,dx\,dy}
\def\dx{\,dx}
\def\dy{\,dy}
\def\wto{\rightharpoonup}

\title{Double-porosity problems for functionals\\ on fractional Sobolev spaces}
\author{
{\sc Andrea Braides
}
\\ Dipartimento di Matematica,
 Universit\`a di Roma `Tor Vergata'\\
via della Ricerca Scientifica, 00133 Rome, Italy\\
\and
{\sc Gianni Dal Maso
}
\\ SISSA, via Bonomea 265, Trieste, Italy
\and
{\sc Andrey Piatnitski}
\\
The Arctic University of Norway, UiT,  Campus
Narvik,\\ P.O. Box 385, Narvik 8505, Norway 
}
\date{
}                                      
\begin{document}

\maketitle

\begin{abstract}
We study the $\Gamma$-limit of high-contrast energies on
$H^{\alpha/2}(\mathbb R^d)$, with $0<\alpha<2$. The coefficient in the integral defining the
squared Gagliardo seminorm is one for pairs of points in the strong phase and
$\e^\alpha$ whenever at least one point lies in a weak inclusion.
The energy also contains a potential depending on the difference between
the unknown and a prescribed datum. For uniformly separated Lipschitz
inclusions of bounded diameter, we construct extension operators with
uniform bounds on the $L^2$ norm and the fractional seminorm.
Assuming weak$^*$ convergence of the phase indicators and convergence
of the cell energies on expanding cubes, we identify the limit.
The fractional kernel is weighted by the product of the strong-phase
densities at its two endpoints. The effective potential contains an
additional term determined by a nonlocal minimization problem coupling
distinct inclusions. We prove that the required limits exist almost
surely for stationary random geometries and are deterministic under
ergodicity. In the periodic case we derive a single-cell formula, which also holds
for nonconvex potentials, and study the large-parameter behaviour
of the quadratic interaction term.



\end{abstract}

\section{Introduction}
In local double-porosity models, the weak inclusions influence the effective
potential through problems that can be solved separately in each inclusion.
Fractional interactions change this picture. Points in different inclusions
still interact, and their contribution survives at the critical contrast.
We show that these interactions give rise to a local effective potential
whose computation involves the entire microscopic geometry. By contrast,
the fractional part of the limit depends on the geometry only through the
density of the strong phase.

In the classical local quadratic setting, a prototype double-porosity energy is

$$
F_\e(u)=\int_{\mathbb R^d\setminus \e E}|\nabla u|^2\dx+\e^2\int_{\e E}|\nabla u|^2\dx
+\lambda\int_{\mathbb R^d}|u-f|^2\dx,
$$
where $E$ is a periodic array of separated Lipschitz inclusions with unit period
and connected complement. The ratio of the two ellipticity constants diverges
as the period tends to zero. The nonlinear theory of \cite{BCP04} yields,
in the topology of convergence of extensions from the strong phase,
$$
F_{\rm hom}(u)=\int_{\mathbb R^d}\langle A_{\rm hom}\nabla u,\nabla u\rangle\dx
+C_E\lambda\int_{\mathbb R^d}|u-f|^2\dx 
+C_\lambda^{\rm loc}\int_{\mathbb R^d}|u-f|^2\dx,
$$
where $C_E=1-|E\cap[0,1]^d|$ is the volume fraction of the strong phase.
Here $A_{\rm hom}$ is the homogenized matrix for the perforated domain
$\mathbb R^d\setminus E$ with Neumann boundary conditions.
The coefficient $C_\lambda^{\rm loc}$, of order $\sqrt{\lambda}$ for large $\lambda$,
results from the competition between the gradient energy and the potential
in the inclusions. Extensions of this variational approach include nonlinear
elasticity \cite{CCD}, oscillating boundaries \cite{GS}, surface energies
\cite{S1,S2} and two-scale methods \cite{CC,BD}.

The PDE literature provides a related perspective. Arbogast, Douglas and
Hornung \cite{ADH} derived a homogenized parabolic equation with a memory
term in a periodic porous medium. We also refer to Allaire \cite{Al92}
for the two-scale approach and to \cite{BMP03} for random media.
In a nonlocal evolutionary setting, Piatnitski and Zhizhina \cite{PZ}
obtained a coupled limit process for high-contrast periodic jumps.
Eliminating the internal variable there leads to memory in time.
Here, minimization over the weak phase produces a correction to a
static potential.

We consider the fractional energy
\begin{eqnarray*}
&&F_\e(u)=\int_{(\mathbb R^d\setminus \e E)^2} \frac{|u(x)-u(y)|^2}{|x-y|^{d+\alpha}}\dxy\\ \nonumber
&&\hskip3.5cm +
\e^\alpha\int_{(\mathbb R^d)^2\setminus(\mathbb R^d\setminus\e E)^2} \frac{|u(x)-u(y)|^2}{|x-y|^{d+\alpha}}\dxy
+\int_{\mathbb R^d}\psi(u(x)-f(x))\dx,
 \end{eqnarray*}
defined on the fractional Sobolev space $H^{\alpha/2}(\mathbb R^d)$ for some $\alpha\in(0,2)$.
The first integral accounts for strong-strong interactions and the second
for weak-weak and weak-strong interactions. On a cube of side $\e$, the
squared fractional seminorm of a rescaled fixed profile scales as
$\e^{d-\alpha}$. The factor $\e^\alpha$ thus brings the weak interaction
energy to the same scale as the potential, whereas repeating a nonconstant
profile on the strong phase would cost an amount of order $\e^{-\alpha}$ per unit volume.

We allow nonperiodic configurations of inclusions satisfying (E1)--(E4)
in Section~\ref{prel-sect}. Suppose that $1_{\mathbb R^d\setminus\e E}$
converges weakly$^*$ to $\theta$ and that the cell energies converge as in
\eqref{def-phi}. With respect to weak $L^2_{\rm loc}$ convergence of extensions
from the strong phase we obtain

\begin{eqnarray*}
&&F_{\rm hom}(u) =
\int_{\mathbb R^d\times \mathbb R^d}
\frac{|u(x)-u(y)|^2}{|x-y|^{d+\alpha}}\theta(x)\theta(y)\dxy\\ \nonumber
&&\hskip3.5cm+ \int_{\mathbb R^d}\psi(u(x)-f(x))\theta(x)\dx +\int_{\mathbb R^d}\varphi(u(x)-f(x))\dx.
 \end{eqnarray*}
At fixed fractional exponent, the coefficient in the first term is the
weak$^*$ limit of the product of the two phase indicators. This agrees
with the averaging mechanism for oscillating Gagliardo energies discussed
in \cite{Focardi,BMPS}. The limit as $\alpha$ approaches $2$ raises a
separate question involving the normalization of the seminorm
\cite{BBM} and the relative scales \cite{BMPS}.
In general, limits of double integrals need not admit a double-integral
representation \cite{BDM2,B-counterexample}. Here we identify the kernel
directly. For comparison, integral representation methods
\cite{DM,BDF,AABPT23,ABCS} play a central role in the derivation of local
limits for discrete and convolution energies \cite{BCP15,BP21,BP20}.

The density $\varphi$ in \eqref{deffin} and \eqref{def-phi} contains the
interactions between distinct inclusions. In the periodic case we show
that a single period suffices if the kernel is summed over all lattice
translates. The proof uses the order structure of scalar functions and
allows nonconvex $\psi$.

For stationary random sets $E^\omega$ we prove almost sure convergence
of both the phase indicators and the cell energies. The limiting
strong-phase density $\vartheta_\omega$ is spatially constant and the
interaction density $\varphi^\omega$ may depend on the realization. Thus

 \begin{eqnarray*}
&&F^\omega_{\rm hom}(u) = (\vartheta_\omega)^2
\int_{\mathbb R^d\times \mathbb R^d}
\frac{|u(x)-u(y)|^2}{|x-y|^{d+\alpha}}\dxy\\ \nonumber
&&\hskip3.5cm +\vartheta_\omega \int_{\mathbb R^d}\psi(u(x)-f(x))\dx+\int_{\mathbb R^d}\varphi^\omega(u(x)-f(x))\dx.
 \end{eqnarray*}
Under ergodicity both quantities are almost surely deterministic.

Sections~\ref{lower} and \ref{upper} prove the two variational bounds.
Section~\ref{random} treats stationary media, and Section~\ref{periodic}
establishes the periodic formula and the growth estimates for quadratic
potentials. Appendix~\ref{ext-sec} contains the extension construction.

\section{Preliminaries and statement of the result}\label{prel-sect}
\paragraph{Perforated domains.}
Fix $0<\alpha<2$. We assume that the closed set $E\subset\mathbb R^d$ is a locally finite union
of nonempty sets $E_j$ satisfying the following conditions.

(E1) (closedness) each $E_j$ is closed;

(E2) (boundedness) there exists $C_1>0$ such that $\operatorname{diam}(E_j)\le C_1$ for all $j$;

(E3) (uniform distance) there exists $C_2>0$ such that
$$
{\rm dist}(E_j,E_k)\ge C_2\qquad\hbox{for all }j\ne k;
$$

(E4) (uniform Lipschitz boundary) there are $r,h,L>0$ such that at every
$x\in\partial E$, in orthonormal coordinates centred at $x$, there is an
$L$-Lipschitz function $\gamma:B_r^{d-1}\to(-h,h)$ with $\gamma(0)=0$ and
\[
 E\cap (B_r^{d-1}\times(-h,h))
 =\{(y,t)\in B_r^{d-1}\times(-h,h):t\le\gamma(y)\}.
\]

We call $E$ the {\em weak phase} and its complement the
{\em strong phase}.

A sufficient condition for (E4) is the uniform two-sided ball condition.
More precisely, suppose that at each $x\in\partial E$ there are two open
balls of fixed radius $C_3>0$, one contained in $E$ and the other in
$\mathbb R^d\setminus E$, both tangent at $x$. This stronger condition
implies that $\partial E$ is uniformly $C^{1,1}$.
We do not require the strong phase to be connected.

Every sequence $\e\to 0^+$ has a subsequence along which
$1_{\mathbb R^d\setminus\e E}$ converges weakly$^*$ in $L^\infty$ to
some $\theta$ with $0<c\le\theta\le1$ almost everywhere. Indeed, each
$E_j$ has a disjoint exterior neighbourhood of width $C_2/3$ in the
strong phase. This neighbourhood contains a ball of radius $C_2/8$
tangent at an extreme point of $E_j$ and hence has volume at least
$c'|E_j|$ by (E2). In any fixed cube, apply this comparison to all
rescaled inclusions meeting the cube, enlarging it by
$\e(C_1+C_2)$ on each side to accommodate the neighbourhoods.
Passing to the limit and differentiating gives the assertion.

\medskip\noindent
{\bf Extension operators.}
Conditions (E1)--(E4) ensure the existence
of linear operators $T_\e:H^{\alpha/2}(\mathbb R^d
\setminus \e E)\to H^{\alpha/2}(\mathbb R^d)$
such that

{\rm (H1)} $T_\e u(x)= u(x)$ for a.e.\ $x\in \mathbb R^d\setminus\e E$,

{\rm (H2)}  (uniform estimate on the $H^{\alpha/2}$-seminorm)
\begin{equation}\label{H2e}
\int_{\mathbb R^d\times \mathbb R^d}\frac{|T_\e u(x)-T_\e u(y)|^2}{|x-y|^{d+\alpha}}\dxy
\le C\int_{(\mathbb R^d\setminus\e E)\times (\mathbb R^d\setminus\e E)} \frac{|u(x)-u(y)|^2}{|x-y|^{d+\alpha}}\dxy,
\end{equation}

{\rm (H3)}  (uniform estimate on the $L^2$-norm)\begin{equation}\label{H3e}
\int_{\mathbb R^d} |T_\e u(x)|^2\dx\le C\int_{\mathbb R^d\setminus \e E} |u(x)|^2\dx.
\end{equation}

We use the extension operators constructed in Appendix~\ref{ext-sec}. Analogous extension results have been proved in \cite{ACDP} for Sobolev spaces on general periodic connected domains, and in \cite{BCD21,BP20} for convolution-type functionals.

\medskip
We assume that $\psi:\mathbb R\to\mathbb R$ satisfies, for some
$0<\lambda_1\le\lambda_2<\infty$ and $L_\psi>0$,
\[
 \lambda_1 z^2\le\psi(z)\le\lambda_2 z^2,\qquad
 |\psi(z)-\psi(z')|\le L_\psi(|z|+|z'|)|z-z'|.
\]
We also assume that there exists $M_\psi>0$ such that truncation at any
level $t\ge M_\psi$ does not increase the potential, i.e.,
\[
 \psi((-t\vee z)\wedge t)\le\psi(z)
 \qquad\text{for all }z\in\mathbb R,\quad t\ge M_\psi.
\]

\medskip\noindent
{\bf High-contrast oscillating energies.}
Fix $f\in L^2(\mathbb R^d)$ and define
$$
F_\e(u)=\int_{\mathbb R^d\times \mathbb R^d} \mu_\e\Big(\frac{x}\e,\frac{y}\e\Big)\frac{|u(x)-u(y)|^2}{|x-y|^{d+\alpha}}\dxy
+\int_{\mathbb R^d}\psi(u(x)-f(x))\dx
$$
for $u\in H^{\alpha/2}(\mathbb R^d)$,
$0<\alpha<2$ (in accordance with \cite[Definition 6.1]{Leoni}),
where
$$
\mu_\e(x,y)=\begin{cases}
1 &\hbox{ if } x,y \in\mathbb R^d\setminus E\\
\e^\alpha&\hbox{ otherwise. }
\end{cases}
$$
\paragraph{The interaction term.}
For a measurable set $A$ write
\[
 [v]_A^2=\int_{A\times A}\frac{|v(x)-v(y)|^2}{|x-y|^{d+\alpha}}\dxy,
 \qquad [v]=[v]_{\mathbb R^d}.
\]
For a bounded open rectangle $A$ with sides parallel to the coordinate axes let
\begin{equation}\label{deffin}
 m(A,s)=\inf\left\{[v]_A^2+\int_{A\cap E}\psi(v)\dx:
 v\in H^{\alpha/2}(A),\ v=s\ \hbox{a.e.\ on } A\setminus E\right\}.
\end{equation}
The integrand of the seminorm vanishes on $(A\setminus E)^2$.
Thus only weak interactions contribute. By extension from a rectangle
\cite{Leoni}, the same infimum is obtained by restricting functions in
$H^{\alpha/2}(\mathbb R^d)$. Working on $A$ allows us to add constants.
The infimum is attained by the direct method. Indeed, the constraint
and the lower bound on $\psi$ control the $L^2$ norm of any minimizing
sequence, and $H^{\alpha/2}(A)$ embeds compactly into $L^2(A)$.

Let $Q=(-1/2,1/2)^d$, $Q_N(x)=x+NQ$ and
$\varphi_N(x,s)=N^{-d}m(Q_N(x),s)$. We assume that for each $s\in\mathbb R$
there exists $\varphi(s)$ such that
\begin{equation}\label{def-phi}
 \lim_{N\to\infty}\sup_{|x|\le KN}|\varphi_N(x,s)-\varphi(s)|=0
 \qquad\hbox{for every }K>0 .
\end{equation}
Here and below the side length $N$ may be real. We apply $T_\e$ to a
function on the whole space by first restricting it to the strong phase.

\begin{theorem}[Double-porosity fractional homogenization]\label{main} Assume {\rm (E1)--(E4)} and {\rm\eqref{def-phi}}.
Suppose also that there exists $\theta\in L^\infty(\mathbb R^{d};[0,1])$
such that $1_{\mathbb R^d\setminus \e E}$ converges weakly$^*$ to $\theta$.
Then the following statements hold.

{\rm(i)} If $(u_\e)$ is a sequence in $H^{\alpha/2}(\mathbb R^d)$
with $F_\e(u_\e)\le C<+\infty$, then there exists
$u\in H^{\alpha/2}(\mathbb R^d)$ such that, along a subsequence,
$T_\e u_\e\wto u$ in $L^2_{\rm loc}(\mathbb R^d)$.

{\rm(ii)} For every $u\in H^{\alpha/2}(\mathbb R^d)$ we have
\begin{eqnarray*}
&&\Gamma\hbox{-}\lim_{\e\to 0} F_\e(u) =
\int_{\mathbb R^d\times \mathbb R^d}
\frac{|u(x)-u(y)|^2}{|x-y|^{d+\alpha}}\theta(x)\theta(y)\dxy\\ \nonumber
&&\hskip3.5cm +\int_{\mathbb R^d}\varphi(u(x)-f(x))\dx+\int_{\mathbb R^d}\psi(u(x)-f(x))\theta(x)\dx,
 \end{eqnarray*}
 with respect to the convergence $T_\e u_\e\wto u$ in $L^2_{\rm loc}(\mathbb R^d)$,
 where $\varphi$ is given by {\rm\eqref{def-phi}}.
\end{theorem}

\begin{proof}[Proof of compactness]
The lower bound on $\psi$ and $f\in L^2$ give a uniform $L^2$ bound on
$u_\e$. By (H2)--(H3), $T_\e u_\e$ is bounded in
$H^{\alpha/2}(\mathbb R^d)$. Weak compactness in this space and compactness
on bounded balls give (i), with strong convergence in $L^2_{\rm loc}$.
In particular, on energy-bounded sequences the convergence in (ii)
implies strong local $L^2$ convergence of the extensions.
\end{proof}

\begin{remark}\label{ex-int-term}\rm
If $\psi(z)=\lambda z^2$, scaling gives $\varphi(s)=C_{\lambda,\alpha} s^2$,
where $C_{\lambda,\alpha}=\varphi(1)$. No positive growth rate follows from
(E1)--(E4) alone. For instance, take closed balls of radius $1/4$ centred at
$2^je_1$, $j\ge1$. Every cube of side $N$ meets at most
$O(\log(2+N))$ balls, uniformly in its centre. Testing with the constant
$s$ gives $\varphi(s)=0$ for every $\lambda>0$, and $\theta=1$.
For a periodic array of nonempty Lipschitz inclusions,
Proposition~\ref{growth} below gives three different growth regimes.
\end{remark}

\section{Lower bound}\label{lower}
We first establish a continuity estimate. Testing with the constant $s$
gives $0\le\varphi_N(x,s)\le\lambda_2 s^2$. If $v$ minimizes the
cell problem at $s$, then
$\lambda_1\int_{Q_N(x)\cap E}|v|^2\le N^d\lambda_2s^2$.
The competitor $v+s'-s$ has unchanged seminorm. The continuity
assumption on $\psi$ and the Cauchy--Schwarz inequality bound the
increase in normalized energy by
$L_\psi(2\sqrt{\lambda_2/\lambda_1}|s|+|s'-s|)|s'-s|$.
Interchanging $s$ and $s'$ gives
\begin{equation}\label{phi-lip}
 |\varphi_N(x,s)-\varphi_N(x,s')|\le C(|s|+|s'|)|s-s'|.
\end{equation}
The same estimate holds for $\varphi$, and the convergence in
\eqref{def-phi} is uniform on bounded sets of $s$ by a finite covering
argument.

Write $S_\e=\mathbb R^d\setminus\e E$, $\chi_\e=1_{S_\e}$ and
$W_\e=(\mathbb R^d)^2\setminus S_\e^2$. For a measurable set of pairs
$D$ put
\[
 J_D(v)=\int_D\frac{|v(x)-v(y)|^2}{|x-y|^{d+\alpha}}\dxy .
\]
We let $F_{\rm hom}(u)$ denote the right-hand side of Theorem~\ref{main}(ii).

\begin{proposition}[Lower bound]
Under the assumptions of Theorem~{\rm\ref{main}}, if
$T_\e u_\e\wto u$ in $L^2_{\rm loc}(\mathbb R^d)$
for some $u\in H^{\alpha/2}(\mathbb R^d)$, then
\[
 \liminf_{\e\to0}F_\e(u_\e)\ge F_{\rm hom}(u).
\]
\end{proposition}
\begin{proof}
Choose a subsequence realizing the liminf, which we may assume is finite.
Set $U_\e=T_\e u_\e$ and $b_\e=u_\e-U_\e$. By compactness,
$U_\e\to u$ strongly in $L^2_{\rm loc}$ and $[U_\e]$ stays bounded.

\medskip\noindent\emph{The strong phase.}
The products $\chi_\e(x)\chi_\e(y)$ converge weakly$^*$ in $L^\infty$
to $\theta(x)\theta(y)$, first by testing against products of $L^1$
functions and then by density. On
$B_R^2\cap\{|x-y|>\delta\}$ the squared increments of $U_\e$ divided
by $|x-y|^{d+\alpha}$ converge in $L^1$ to those of $u$.
Restricting to these sets and then letting $\delta\to 0^+$ and
$R\uparrow\infty$ yields
\[
 \liminf_{\e\to0}[u_\e]_{S_\e}^2\ge
 \int_{\mathbb R^d\times\mathbb R^d}
 \theta(x)\theta(y)\frac{|u(x)-u(y)|^2}{|x-y|^{d+\alpha}}\dxy .
\]
Similarly, $\psi(U_\e-f)\to\psi(u-f)$ in $L^1(B_R)$ by the continuity
estimate for $\psi$. Hence
\[
 \liminf_{\e\to0}\int_{S_\e}\psi(u_\e-f)\dx
 \ge\int_{\mathbb R^d}\theta\psi(u-f)\dx .
\]

\medskip\noindent\emph{The weak phase.}
Since $b_\e=0$ on $S_\e$, the triangle inequality gives
\[
 \left|\e^{\alpha/2}J_{W_\e}(u_\e)^{1/2}
          -\e^{\alpha/2}[b_\e]\right|
 \le\e^{\alpha/2}[U_\e]\longrightarrow0 .
\]
Both quantities inside the absolute value are bounded, so their squares differ by $o(1)$.

Fix a macroscopic side length $h>0$ and tile space, up to null sets,
by the cubes $D_k=h(k+Q)$, $k\in\mathbb Z^d$. Write $P_h$ for averaging on these
cubes. Set $g_\e=U_\e-f$, $g=u-f$ and $s_{\e,k}=(P_hg_\e)|_{D_k}$.
Jensen's inequality and the diameter of the cubes give
\[
 \|U_\e-P_hU_\e\|_2^2
 \le d^{(d+\alpha)/2}h^\alpha\sum_k[U_\e]_{D_k}^2
 \le Ch^\alpha .
\]
Consequently $\|g_\e-P_hg_\e\|_2\le Ch^{\alpha/2}+\|f-P_hf\|_2=:r(h)$,
where $r(h)\to0$ by density of smooth compactly supported functions
and the contraction property of $P_h$. The $L^2$ bounds and the
assumptions on $\psi$ imply
\[
 \int_{\e E}|\psi(u_\e-f)-\psi(b_\e+P_hg_\e)|\dx\le C r(h).
\]
Discard all interactions between different cubes. On $D_k$ the
function $b_\e+s_{\e,k}$ equals $s_{\e,k}$ on the strong phase.
Rescaling by $\e$ and writing $N=h/\e$ we obtain
\begin{align*}
 &\e^\alpha J_{W_\e}(u_\e)+\int_{\e E}\psi(u_\e-f)\dx\\
 &\quad\ge\sum_k\left(\e^\alpha[b_\e]_{D_k}^2+
 \int_{D_k\cap\e E}\psi(b_\e+s_{\e,k})\dx\right)-Cr(h)+o(1)\\
 &\quad\ge\sum_k h^d\varphi_N(Nk,s_{\e,k})-Cr(h)+o(1).
\end{align*}
For each fixed $k$, $s_{\e,k}$ converges to the average of $g$ on $D_k$.
By \eqref{def-phi}, \eqref{phi-lip} and Fatou's lemma for the series,
the liminf is at least $\int_{\mathbb R^d}\varphi(P_hg)\dx-Cr(h)$.
Letting $h\to 0^+$ and using \eqref{phi-lip} again gives
$\int_{\mathbb R^d}\varphi(g)\dx$. Adding the three bounds proves
the proposition.
\end{proof}

\section{Upper bound}\label{upper}
For $0<M<N$ let $\varphi_{M,N}(x,s)$ denote the normalized cell
minimum defining $\varphi_N(x,s)$ with the additional condition
$v=s$ on $Q_N(x)\setminus Q_M(x)$. In both problems we may impose
\begin{equation}\label{trunc}
 |v|\le\max\{|s|,M_\psi\}
\end{equation}
by truncation. The same compactness argument gives attainment.

\begin{proposition}\label{boundary-corr}
Suppose that $M=M(N)$ satisfies $\delta=N-M\to\infty$ and $\delta/N\to0$. Then
$\varphi_{M,N}(x,s)-\varphi_N(x,s)\to0$ uniformly in $x$ and for
$s$ in bounded sets.
\end{proposition}
\begin{proof}
The difference is nonnegative. Put $D=Q_N(x)$ and take a minimizer $v$
of the free cell problem satisfying \eqref{trunc}. For large $N$ choose
a Lipschitz cutoff $\zeta$ between zero and one, equal to one on
$Q_{2M-N}(x)$ and zero outside $Q_M(x)$, with Lipschitz constant
at most $C/\delta$. Set $w=s+\zeta(v-s)$. For every $y\in D$,
\[
 \int_D\frac{|\zeta(z)-\zeta(y)|^2}{|z-y|^{d+\alpha}}\,dz
 \le C\int_0^\infty\min\{1,r^2/\delta^2\}r^{-1-\alpha}\,dr
 \le C'\delta^{-\alpha}.
\]
Writing $w(z)-w(y)=\zeta(z)(v(z)-v(y))+(\zeta(z)-\zeta(y))(v(y)-s)$
and using Young's inequality on all of $D^2$ gives, for $\eta>0$,
\[
 [w]_D^2\le(1+\eta)[v]_D^2+C_\eta\delta^{-\alpha}\|v-s\|_{L^2(D)}^2.
\]
For $|s|\le T$ the squared norm is bounded by $C_TN^d$, while the
potential changes only in a layer of volume at most $C\delta N^{d-1}$.
Thus
\[
 0\le\varphi_{M,N}(x,s)-\varphi_N(x,s)
 \le\eta\lambda_2 T^2+C_{\eta,T}\delta^{-\alpha}+C_T\delta/N .
\]
Let $N\to\infty$ and then $\eta\to 0^+$.
\end{proof}

\begin{proposition}[Upper bound]\label{limsup}
Under the assumptions of Theorem~{\rm\ref{main}}, for every
$u\in H^{\alpha/2}(\mathbb R^d)$ there exists a sequence $(u_\e)$ in $H^{\alpha/2}(\mathbb R^d)$ such that
$T_\e u_\e\to u$ in $L^2(\mathbb R^d)$ and
$\limsup_{\e\to0}F_\e(u_\e)\le F_{\rm hom}(u)$.
\end{proposition}
\begin{proof}
Let $g=u-f$. Use the cubes $D_k$, the averages $P_h$ and $N=h/\e$
from the lower bound. Fix $h,R>0$ and write $I=\{k:|hk|<R\}$,
$D=\bigcup_{k\in I}D_k$ and $s_k=(P_hg)|_{D_k}$.
Take $\delta=\sqrt N$, $M=N-\delta$ for $N>1$.
For $k\in I$ let $v_k$ attain $\varphi_{M,N}(Nk,s_k)$ and set
\[
 b_\e(x)=
 \begin{cases}
 v_k(x/\e)-s_k & x\in D_k,\ k\in I,\\
 0& x\notin D ,
 \end{cases}
 \qquad u_\e=u+b_\e .
\]
Then $b_\e=0$ on $S_\e$. Testing with $s_k$ and using coercivity gives
\[
 \|b_\e\|_2^2\le C\sum_{k\in I}h^d|s_k|^2\le C\|g\|_2^2 .
\]
In each cube the correction vanishes within distance $a=\e\delta/2$
of its boundary. Summing over all ordered pairs of distinct cubes and
using symmetry yields
\begin{align}
 \e^\alpha\sum_{k\ne j}J_{D_k\times D_j}(b_\e)
 &\le4\e^\alpha\|b_\e\|_2^2\int_{|z|\ge a}|z|^{-d-\alpha}\,dz
 \le C\delta^{-\alpha}\|b_\e\|_2^2 .\label{cross}
\end{align}
This proves $u_\e\in H^{\alpha/2}(\mathbb R^d)$. Since $b_\e$ vanishes
on the strong phase, $T_\e u_\e=T_\e u\to u$ in $L^2$. Indeed, for
smooth compactly supported $u$ the scaled construction in
Appendix~\ref{ext-sec} takes convex averages of values within distance
$C\e$, so the assertion follows from uniform continuity and bounded
support. Density and (H3) give the general case.

All strong pairs contribute exactly $[u]_{S_\e}^2$. This term and
$\int_{S_\e}\psi(g)\dx$ converge to the corresponding terms in
$F_{\rm hom}$ by weak$^*$ convergence against fixed $L^1$ functions.
By \eqref{cross} and the cell bound, $\e^\alpha[b_\e]^2$ is bounded.
As in the lower bound, $\e^\alpha J_{W_\e}(u_\e)=\e^\alpha[b_\e]^2+o(1)$,
this time using $\e^{\alpha/2}[u]\to0$. Moreover,
\[
 \int_{D\cap\e E}|\psi(b_\e+g)-\psi(b_\e+P_hg)|\dx
 \le C\|g\|_2\|g-P_hg\|_2.
\]
Combining these estimates and changing variables on each active cube gives
\begin{align*}
 &\e^\alpha J_{W_\e}(u_\e)+\int_{\e E}\psi(u_\e-f)\dx\\
 &\quad\le\sum_{k\in I}h^d\varphi_{M,N}(Nk,s_k)
 +C\|g\|_2\|g-P_hg\|_2+\lambda_2\int_{\mathbb R^d\setminus D}|g|^2\dx+o(1).
\end{align*}
For fixed $h,R$ the sum is finite. Proposition~\ref{boundary-corr}
and \eqref{def-phi} give its limit $\int_D\varphi(P_hg)\dx$.
Let $R\uparrow\infty$ and then $h\to 0^+$. By \eqref{phi-lip}
this gives the desired bound. Choose $h_j\to 0^+$
and $R_j\uparrow\infty$ so that the limiting errors tend to zero.
Then choose a strictly decreasing sequence $\e_j\to 0^+$ such that
the estimates for $(h_j,R_j)$ hold to within $1/j$ whenever $\e<\e_j$.
Using $(h_j,R_j)$ for $\e_{j+1}\le\e<\e_j$ gives a single recovery sequence.
This completes the proof of Theorem~\ref{main}.
\end{proof}

\section{Random double-porosity homogenization}\label{random}
Let $(\Omega,{\mathcal F}, P)$ be a probability space equipped with a measure-preserving dynamical system $\{\tau_x\}$ satisfying

\smallskip
(i) each $\tau_z$, $z\in\mathbb R^d$, is a measurable bijection of $\Omega$, $\tau_0$ is the identity and $\tau_{x+y}=\tau_x\circ\tau_y$ for all $x,y\in\mathbb R^d$;

\smallskip
(ii) $P(\tau_x (A))=P(A)$ for all $A\in \mathcal F$ and $x\in \mathbb R^d$;

\smallskip
(iii) $(x,\omega)\mapsto \tau_x(\omega)$ is $\mathcal B(\mathbb R^d)\otimes\mathcal F$-measurable.

A dynamical system is called {\em ergodic} if every set $A\in\mathcal F$ satisfying $\tau_x(A)=A$ for every $x\in\mathbb R^d$ satisfies $P(A)\in\{0,1\}$.

\smallskip

We assume that there exists $\Omega_1\in\mathcal F$ such that
$0<P(\Omega_1)<1$ and the set
\begin{equation}\label{eomega}
E^\omega=\big\{ x\in\mathbb R^d: \tau_x\omega\in \Omega_1\big\}
\end{equation}
almost surely satisfies (E1)--(E4) with deterministic geometric constants. We denote the corresponding extension operators by $T^\omega_\e$.
Note that
$$
E^{\tau_z\omega}=\big\{ x\in\mathbb R^d: \tau_{x+z}\omega\in \Omega_1\big\}=
E^{\omega}-z.
$$
For each $\omega$ and
$f\in L^2(\mathbb R^d)$
we define
\begin{equation}\label{fomegae}
F^\omega_\e(u)=\int_{\mathbb R^d\times \mathbb R^d} \mu^\omega_\e\Big(\frac{x}\e,\frac{y}\e\Big)\frac{|u(x)-u(y)|^2}{|x-y|^{d+\alpha}}\dxy
+\int_{\mathbb R^d}\psi(u-f)\dx
\end{equation}
for $u\in H^{\alpha/2}(\mathbb R^d)$,
$0<\alpha<2$,
where
$$
\mu^\omega_\e(x,y)=\begin{cases}
1 &\hbox{ if } x,y \in\mathbb R^d\setminus E^\omega\\
\e^\alpha&\hbox{ otherwise. }
\end{cases}
$$
Note that $\mu^{\tau_z\omega}_\e(x,y)=\mu^{\omega}_\e(x+z,y+z)$.

Let $m_\omega$ and $\varphi_N^\omega$ be defined as in
\eqref{deffin} and the subsequent paragraph with $E^\omega$ in place of $E$.

\begin{proposition}\label{phiom-prop}
Almost surely there is a function $\varphi^\omega$ such that for every
$K,T>0$,
\begin{equation}\label{phiom}
 \lim_{N\to\infty}\sup_{\substack{|x|\le KN\\ |s|\le T}}
 |\varphi_N^\omega(x,s)-\varphi^\omega(s)|=0 .
\end{equation}
If the action is ergodic, $\varphi^\omega$ is almost surely deterministic.
\end{proposition}
\begin{proof}
Fix $s$. Translation gives $m_{\tau_z\omega}(A,s)=m_\omega(A+z,s)$.
If $A$ is partitioned up to null sets into finitely many rectangles $A_i$,
restricting an admissible function to the $A_i$ and dropping the
nonnegative interactions between them gives
\[
 m_\omega(A,s)\ge\sum_i m_\omega(A_i,s).
\]
In particular $m_\omega$ is increasing under inclusion of rectangles.
Since $0\le m_\omega(A,s)\le |A|\psi(s)$, the process
$|A|\psi(s)-m_\omega(A,s)$ is nonnegative, stationary and subadditive.

To check measurability, minimize over all $v\in H^{\alpha/2}(A)$ the energy
\[
 [v]_A^2+\int_{A\cap E^\omega}\psi(v)\dx+
 n\int_{A\setminus E^\omega}|v-s|^2\dx .
\]
For each positive integer $n$ its infimum is measurable. Indeed, the
integrands are jointly measurable in space and $\omega$ for fixed $v$,
and continuity in $v$ allows minimization over a fixed countable dense
subset. The infima increase to $m_\omega(A,s)$. To see this, take
near-minimizers with error $1/n$. The seminorm, the potential and the
penalty give a uniform $H^{\alpha/2}(A)$ bound. Along a subsequence
the functions converge strongly in $L^2(A)$ to an admissible function,
since the constraint error tends to zero. Lower semicontinuity gives
the claim.

Apply the multiparameter subadditive ergodic theorem
\cite[Theorems 2.4 and 2.7]{AK} to the complement process above
on lattice rectangles (identified with their interiors).
For each rational $s$, on a common event of full probability,
\[
 \lim_{n\to\infty}\frac{m_\omega(nB,s)}{|nB|}=\varphi^\omega(s)
\]
for integer $n$ and every fixed cube $B$ with integer vertices and
sides parallel to the axes, with the same limit for all such cubes.
Here we have intersected countably many events.

We now consider moving centres. Given $N_j\to\infty$ and
$|x_j|\le KN_j$, pass to a subsequence with $x_j/N_j\to z$.
Choose rational cubes $B^-,B^+$ with
$\overline{B^-}\subset Q_1(z)$ and $\overline{Q_1(z)}\subset B^+$.
For a common denominator $q$ of their vertices and
$n_j=\lfloor N_j/q\rfloor$, eventually
\[
 n_j(qB^-)\subset Q_{N_j}(x_j)\subset n_j(qB^+).
\]
Monotonicity bounds the lower and upper limits of the normalized
energies by $|B^-|\varphi^\omega(s)$ from below and
$|B^+|\varphi^\omega(s)$ from above. Let both volumes tend to one.
The subsequence argument gives uniform convergence for $|x|\le KN$.
Estimate \eqref{phi-lip} extends the limit from rational to real $s$
and gives uniform convergence on compact intervals.

Finally, the event of common convergence on the countable family of
integer cubes and rational parameters is invariant under every real
translation. Indeed, the moving-centre conclusion just proved applies
to every fixed translate of each dilated cube, with the same limit.
Thus $\varphi^\omega(s)$, extended by zero off this event, is invariant
under the full action. Ergodicity gives the last assertion first for
rational $s$ and then by continuity for all $s$.
\end{proof}

\begin{theorem}[Random homogenization]\label{random-main}
Let $E^\omega$ be defined by {\rm\eqref{eomega}} and satisfy
{\rm(E1)--(E4)} almost surely with deterministic constants.
Then almost surely $1_{\mathbb R^d\setminus\e E^\omega}$ converges
weakly$^*$ in $L^\infty$ to a spatially constant $\vartheta_\omega$.
Let $\varphi^\omega$ be as in {\rm\eqref{phiom}}.
Almost surely, for every $u\in H^{\alpha/2}(\mathbb R^d)$,
the energies in {\rm\eqref{fomegae}} satisfy
\begin{eqnarray*}
&&\Gamma\hbox{-}\lim_{\e\to 0} F^\omega_\e(u) = \vartheta_\omega^2
\int_{\mathbb R^d\times \mathbb R^d}
\frac{|u(x)-u(y)|^2}{|x-y|^{d+\alpha}}\dxy\\ \nonumber
&&\hskip3.5cm +\int_{\mathbb R^d}\varphi^\omega(u(x)-f(x))\dx+\vartheta_\omega\int_{\mathbb R^d}\psi(u(x)-f(x))
\dx,
 \end{eqnarray*}
 with respect to the convergence $T^\omega_\e u_\e\wto u$ in $L^2_{\rm loc}(\mathbb R^d)$. If the action is ergodic, then $\vartheta_\omega$ and
$\varphi^\omega$ are almost surely constant in $\omega$, and the
$\Gamma$-limit is deterministic.
\end{theorem}

\begin{proof}
Let $\mathcal I$ be the invariant $\sigma$-algebra and set
$\vartheta_\omega=\mathbb E[1_{\Omega\setminus\Omega_1}\mid\mathcal I](\omega)$.
For every cube $B$ with rational vertices and sides parallel to the axes,
the multiparameter pointwise ergodic theorem gives, almost surely,
\[
 \int_B1_{\mathbb R^d\setminus\e E^\omega}(x)\dx
 =\e^d\int_{\e^{-1}B}1_{\Omega\setminus\Omega_1}(\tau_y\omega)\dy
 \longrightarrow |B|\vartheta_\omega .
\]
Intersecting these countably many events and using density of the span
of the indicators in $L^1$ proves weak$^*$ convergence. Apply
Proposition~\ref{phiom-prop} and Theorem~\ref{main}. In the ergodic
case $\vartheta_\omega=1-P(\Omega_1)$ almost surely.
\end{proof}

\subsection{Examples of stationary geometries}
\subsubsection{A Poisson--Voronoi construction}

Let $P^\omega$ be a homogeneous Poisson point process of intensity one,
with the ergodic translation action $P^{\tau_x\omega}=P^\omega-x$.
For each $x\in P^\omega$, let $V_x$ be its Voronoi cell and set
$r_x=\operatorname{dist}(x,\partial V_x)$. Fix $0<r<R$ and let
$P^\omega_{r,R}=\{x\in P^\omega:r\le r_x\le R\}$. Define
$$
E^\omega= \bigcup_{x\in P^\omega_{r,R}} \overline B_{r_x/2}(x).
$$
By construction $E^\omega$ satisfies (E1)--(E4) with $C_1=R$ and $C_2=r$. Indeed, the two-sided ball condition holds with radius $C_3=r/2$.
Taking $\Omega_1=\{\omega\in\Omega:0\in E^\omega\}$ gives
\eqref{eomega}. The properties of the Poisson process imply $0<P(\Omega_1)<1$. By ergodicity, Theorem~\ref{random-main} gives a deterministic limit.

\subsubsection{Bernoulli site percolation}
Let $(a_j)_{j\in\mathbb Z^d}$ be independent Bernoulli variables with parameter $0<p<1$. A site is open if $a_j=1$. Fix $0<r<1/2$ and set
$$
E^a=\bigcup_{\{j\in\mathbb Z^d:  j \hbox{ \scriptsize is open}\}}\overline B_r(j).
$$
The balls satisfy (E1)--(E4). To obtain stationarity under real
translations, take an independent uniform phase $\xi\in[0,1)^d$ and
set $\widetilde E^{(a,\xi)}=E^a+\xi$. Explicitly, for
$\xi-x=n+\xi'$ with $n\in\mathbb Z^d$ and $\xi'\in[0,1)^d$, define
\[
 \tau_x(a,\xi)=((a_{j-n})_{j\in\mathbb Z^d},\xi').
\]
Decomposing successive translations into integer and fractional parts
gives the group law. Conditional on the phase, the shifted marks retain
their product law, and translation modulo one preserves the uniform law.
Moreover $\widetilde E^{\tau_x(a,\xi)}=\widetilde E^{(a,\xi)}-x$,
so we take $\Omega_1$ to be the event that the origin is covered.
For an invariant event, invariance under the integer shifts and
ergodicity of the Bernoulli shift imply that its indicator depends
almost surely only on the phase. Invariance under all torus translations
then makes it almost surely constant. Theorem~\ref{random-main}
therefore gives a deterministic limit.

\subsubsection{Random ellipsoids with periodically spaced centres}

Let $(\xi_z)_{z\in\mathbb Z^d}$ be i.i.d.\ random vectors
with values in $[r,R]^d$, where $0<r<R<1/2$. For each $z\in\mathbb Z^d$,
let $E^\omega_z$ be the closed ellipsoid centred at $z$ with semiaxes
of lengths $\xi_z^1(\omega),\ldots,\xi_z^d(\omega)$ along the coordinate
axes. Set
$$
E^\omega=\bigcup_{z\in \mathbb Z^d} E^\omega_z.
$$
The uniform bounds on the semiaxes give uniform Lipschitz charts,
and adjacent ellipsoids are separated by at least $1-2R$.
Using the same independent phase and shift action as above, with the
semiaxis vectors as marks, gives a stationary ergodic geometry.
Theorem~\ref{random-main} applies again.

\section{Periodic media}\label{periodic}
Assume that $E$ satisfies (E1)--(E4) and is invariant under integer
translations, with $0<|E\cap Y|<1$ for $Y=[0,1)^d$.
On the torus with normalized Lebesgue measure let $\tau_x\omega=\omega+x$
modulo $\mathbb Z^d$ and $\Omega_1=E\cap Y$. Then $E^\omega=E-\omega$
and the action is ergodic. Proposition~\ref{phiom-prop} gives
\eqref{def-phi} for the original set $E$ by translating the centres
by a single good phase. Thus Theorem~\ref{main} applies with
$\theta=|Y\setminus E|$ and deterministic $\varphi$.

\begin{proposition}[A single-period formula]\label{single}
Let $\mathcal A_s$ consist of $\mathbb Z^d$-periodic functions
$v\in H^{\alpha/2}_{\rm loc}(\mathbb R^d)$ equal to $s$ almost everywhere
outside $E$. Then
\begin{equation}\label{periodic-formula}
 \varphi(s)=\inf_{v\in\mathcal A_s}\left\{
 \int_Y\int_{\mathbb R^d}
 \frac{|v(x)-v(y)|^2}{|x-y|^{d+\alpha}}\dy\dx+
 \int_{E\cap Y}\psi(v)\dx\right\}.
\end{equation}
\end{proposition}
\begin{proof}
Let $N$ be a positive integer and set $D=(0,N)^d$. Restricting a periodic
competitor to $D$ and discarding interactions with its exterior gives
$\varphi(s)$ less than or equal to the right-hand side of
\eqref{periodic-formula} after division by $N^d$ and passage to the limit.

Conversely, take $M=N-\sqrt N$ and a minimizer on $D$ with the
boundary condition of Proposition~\ref{boundary-corr} and bound
\eqref{trunc}. Extend it $N$-periodically to a function $w$.
The extension is locally in $H^{\alpha/2}$ since it is constant near
the faces. Write $\mathcal E_D(w)$ for the expression in braces in
\eqref{periodic-formula} with $Y$ replaced by $D$. The additional
interactions satisfy
\[
 J_{D\times D^c}(w)\le
 4\int_D |w(x)-s|^2\dx
 \int_{|z|\ge (N-M)/2}|z|^{-d-\alpha}\,dz .
\]
Indeed, split the difference at $s$. For the term at the second endpoint,
translate each exterior box $D+Nk$ back to $D$, sending $D$ to $D-Nk$,
and interchange the variables. The two terms are therefore equal.
By Proposition~\ref{boundary-corr}, $N^{-d}\mathcal E_D(w)\to\varphi(s)$.

For each $x$ arrange the $N^d$ numbers $w(x+j)$,
$j\in\{0,\ldots,N-1\}^d$, in nondecreasing order and denote them by
$v_1(x),\ldots,v_{N^d}(x)$. Integer shifts permute the original list,
so every $v_i$ is one-periodic and equals $s$ off $E$. For each $x,y$,
\[
 \sum_i|v_i(x)-v_i(y)|^2
 \le\sum_j|w(x+j)-w(y+j)|^2 .
\]
Indeed, pairing two ordered lists maximizes the sum of products, as
one sees by removing inversions. Sorting preserves the sum of the
potentials at each point. Integrating over $Y\times\mathbb R^d$ for
the seminorm and $Y\cap E$ for the potential gives
$\sum_i\mathcal E_Y(v_i)\le\mathcal E_D(w)$. In particular the $v_i$
are locally in $H^{\alpha/2}$ by the energy bound, periodicity and boundedness.
One of them has energy at most $N^{-d}\mathcal E_D(w)$, proving the
reverse inequality.
\end{proof}

Equivalently, on $Y\times Y$ the kernel is
$\sum_{j\in\mathbb Z^d}|x-y+j|^{-d-\alpha}$. Thus the single-period
formula retains the interaction with every periodic copy. The sorting
argument uses the scalar order and requires no convexity of $\psi$.

\begin{proposition}[Quadratic potential]\label{growth}
Under the periodic assumptions of this section, let $\psi(z)=\lambda z^2$.
Then $\varphi(s)=C_{\lambda,\alpha} s^2$, and for $\lambda\ge2$,
\[
 c\,G_\alpha(\lambda)\le C_{\lambda,\alpha}\le C\,G_\alpha(\lambda),\qquad
 G_\alpha(\lambda)=
 \begin{cases}
 1&0<\alpha<1,\\
 \log\lambda&\alpha=1,\\
 \lambda^{(\alpha-1)/\alpha}&1<\alpha<2 ,
 \end{cases}
\]
where $c,C>0$ are independent of $\lambda$.
\end{proposition}
\begin{proof}
By homogeneity, it suffices to consider $s=1$. We give the boundary-layer
estimates explicitly, in view of the related changes of scale in
fractional phase transitions \cite{SV,Solci}.
The Lipschitz charts and compactness modulo translations give
\[
 |\{x\in Y:\operatorname{dist}(x,\partial E)<r\}|\le Cr
 \qquad(0<r\le1).
\]
Indeed, finitely many smaller charts cover the boundary modulo periods,
and in each chart the neighbourhood lies in a vertical strip of thickness
at most $2(1+L)r$ for small $r$. For $0<\delta<1$ use
$v_\delta(x)=(1-\operatorname{dist}(x,E^c)/\delta)_+$.
Its potential is at most $C\lambda\delta$. For $|z|=r\le1$ the
increment vanishes outside the $(r+\delta)$-neighbourhood of the
boundary, and its magnitude is bounded by $\min\{1,r/\delta\}$.
Consequently
\[
 \int_Y|v_\delta(x+z)-v_\delta(x)|^2\dx
 \le C\begin{cases}r^2/\delta&r\le\delta,\\ r&\delta<r\le1.\end{cases}
\]
For larger $r$ the integral is bounded by one. Radial integration gives
\[
 C_{\lambda,\alpha}\le C\left(\lambda\delta+
 \delta^{-1}\int_0^\delta r^{1-\alpha}\,dr+
 \int_\delta^1r^{-\alpha}\,dr+1\right).
\]
Taking $\delta=\lambda^{-1/\alpha}$ proves the upper bound.

For the converse, translate the period cell so that it contains a
smaller boundary chart. In its coordinates write
$x=(z,\gamma(z)-t)$ for $z$ in a fixed smaller base and $0<t<t_0$.
The exterior contains the points $(z',\gamma(z')+r)$ for
$|z'-z|<t$ and $0<r<t$, after decreasing $t_0$. This set has volume
at least $ct^d$ and lies within distance $Ct$ of $x$. Hence the
interaction of $x$ with the strong phase costs at least
$c t^{-\alpha}|v(x)-1|^2$. Adding the potential and minimizing pointwise
gives
\[
 \min_{a\in\mathbb R}\{ct^{-\alpha}(1-a)^2+\lambda a^2\}
 =\frac{c\lambda}{c+\lambda t^\alpha}.
\]
Integration in the chart yields
$C_{\lambda,\alpha}\ge c'\lambda^{1-1/\alpha}
\int_0^{t_0\lambda^{1/\alpha}}(1+r^\alpha)^{-1}\,dr$.
This has the three stated orders as $\lambda\to\infty$.
Adjusting constants covers the remaining bounded interval.
\end{proof}

\appendix
\section{Construction of the extension operators}\label{ext-sec}

Let $K$ be a closed set satisfying the uniform chart condition (E4). We use cylinders
      \begin{equation*}
      G^{M,h}_0:= B_M^{d-1}\times[-h,h],
      \end{equation*}
for some $M>0$ and $h\ge M$, where $B_M^{d-1}$ denotes the ball of centre $0$ and radius $M$ in $\mathbb R^{d-1}$. For an arbitrary vector $\xi\in S^{d-1}$, $G^{M,h}(\xi)$ denotes the cylinder obtained by a rotation $\mathcal O$ of $G^{M,h}_0$ that maps the last coordinate vector to $\xi$, and for $x\in\R^d$, we set $G^{M,h}(\xi,x)=G^{M,h}(\xi)+x$. Here, $S^{d-1}$  denotes the unit sphere in $\R^d$. In the cylinder $G^{M,h}(\xi, x)$, we introduce orthonormal coordinates $(y_1,\dots, y_d)$ in such a way that $y_d$ is directed along the vector $\xi$ and the point $(y_1,\dots, y_d)=(0,\dots, 0)$ coincides with $x$, the centre of $G^{M,h}(\xi,x)$. For every $x\in\partial K$, we choose $\xi(x)\in S^{d-1}$ such that, in the coordinates $(y_1,\dots, y_d)$ described above, the set $K\cap G^{M,h}(\xi(x),x)$ is the subgraph of a Lipschitz function with Lipschitz constant $L$.
We set $\sigma_L:=L/\sqrt{1+L^2}\in(0,1)$, and note that for $v\in\R^d$ and $\xi\in S^{d-1}$ the inequality $\langle v,\xi\rangle>L|v-\langle v,\xi\rangle\xi|$ is equivalent to $\langle v,\xi\rangle>\sigma_L|v|$. Hence, if $h\ge LM$, the property above is equivalent to assuming that

(a) for any $x'\in G^{M,h}(\xi(x),x)$ and $x''\in G^{M,h}(\xi(x),x)\cap\partial K$ the inequality $\langle x'-x'',\xi(x)\rangle> \sigma_L|x'-x''|$ implies that $x'\not\in K$;

(b) for any $x'\in G^{M,h}(\xi(x),x)$ and $x''\in G^{M,h}(\xi(x),x)\cap\partial K$ the inequality $\langle x'-x'',\xi(x)\rangle<- \sigma_L|x'-x''|$ implies that $x'\in K$.

After increasing $L$ and reducing $M$ if necessary, we may assume $L\ge1$ and $h=LM$. Set $c_0=1/\sqrt{1+L^2}$.

\medskip

We first show that the graph property is preserved under suitable positive linear combinations of directions. Recall that $\sigma_L^2+c_0^2=1$.\\
Let $\xi^1,\ldots, \xi^N$ be elements of $S^{d-1}$, $\hat x_1,\ldots, \hat x_N\in \partial K$, and $\alpha_1,\ldots,\alpha_N$ be positive numbers.
Assume that \\
1. \ in each cylinder $G^{M,LM}(\xi^\ell, \hat x_\ell)$, $\ell=1,\ldots, N$,  the set  $K\cap G^{M,LM}(\xi^\ell, \hat x_\ell)$ is the subgraph of a Lipschitz function with Lipschitz constant $L$.

Letting $\tilde \xi=\sum\limits_{\ell=1}^N \alpha_\ell\xi^\ell$, we also assume that the following conditions hold:\\
2. \  $|\tilde\xi|\geqslant c_0\sum\limits_{\ell=1}^N \alpha_\ell$;\\
3. \  $\overline B_{7(1+L^2)\tilde M}(\tilde x) \subset \bigcap\limits_{\ell=1}^N G^{M,LM}(\xi^\ell,\hat x_\ell)$, where
$\tilde x\in\partial K$, and $\tilde M$ is a positive number.

\noindent We set $\tilde q=\frac{\tilde\xi}{|\tilde\xi|}$.

\begin{lemma}\label{l_addbya3}  Under conditions {\rm 1.--3.},
  the set $G^{\tilde M,L\tilde M}(\tilde q, \tilde x)\cap K$ coincides with the subgraph of a Lipschitz function with Lipschitz constant
  $L$.
\end{lemma}
\begin{proof}
For $\ell=1,\ldots,N$ we consider the open convex cones $C_\ell=\{v\in\R^d: \langle v,\xi^\ell\rangle>\sigma_L|v|\}$, and we set $B=\overline B_{7(1+L^2)\tilde M}(\tilde x)$. By conditions 1 and 3, properties (a) and (b) hold in $B$ with respect to each direction $\xi^\ell$; that is, for all $x'\in B$, $x''\in B\cap\partial K$, and $\ell\in\{1,\ldots,N\}$ we have
\begin{equation}\label{cones}
x'-x''\in C_\ell\ \Longrightarrow\ x'\not\in K,\qquad\qquad x''-x'\in C_\ell\ \Longrightarrow\ x'\in K.
\end{equation}

{\em Step $1$.} We claim that if $p\in B\setminus K$, $v\in C_\ell$ for some $\ell$, and $p+v\in B$, then $p+v\not\in K$. Indeed, suppose that $p+v\in K$. Since $K$ is closed and $p\not\in K$, the number $t_0=\min\{t\in[0,1]: p+tv\in K\}$ is well defined and strictly positive, and $p':=p+t_0v\in B\cap\partial K$ by the convexity of $B$. Since $p'-p=t_0v\in C_\ell$, the second implication in \eqref{cones} gives $p\in K$, which is a contradiction.

{\em Step $2$.} Let $\beta_\ell=\alpha_\ell/\sum_{m=1}^N\alpha_m$. We claim that for every $v\in\R^d$ such that $\langle v,\tilde q\rangle>\sigma_L|v|$ there exist $v_\ell\in C_\ell$ with $|v_\ell|\le 3|v|/c_0$ such that
$$
v=\sum_{\ell=1}^N\beta_\ell v_\ell.
$$
To prove this, let $\bar\xi=\sum_{\ell=1}^N\beta_\ell\xi^\ell=|\bar\xi|\tilde q$, and note that $c_0\le|\bar\xi|\le1$ by condition 2. We set $\hat v=v/|v|$,
$$
s=\frac{|v|}{\langle\bar\xi,\hat v\rangle},\qquad w=\langle\bar\xi,\hat v\rangle\hat v-\bar\xi,\qquad v_\ell=s(\xi^\ell+w).
$$
Since $\langle\bar\xi,\hat v\rangle=|\bar\xi|\langle\tilde q,\hat v\rangle>c_0\sigma_L$, the number $s$ is well defined, and $0<s<|v|/(c_0\sigma_L)\le\sqrt2|v|/c_0$, where we have used that $\sigma_L\ge1/\sqrt2$ since $L\ge1$. Moreover,
$$
|w|^2=|\bar\xi|^2-\langle\bar\xi,\hat v\rangle^2=|\bar\xi|^2\big(1-\langle\tilde q,\hat v\rangle^2\big)<1-\sigma_L^2=c_0^2.
$$
We then have $\sum_\ell\beta_\ell v_\ell=s(\bar\xi+w)=s\langle\bar\xi,\hat v\rangle\hat v=v$, and $|v_\ell|\le s(1+c_0)\le 2\sqrt2|v|/c_0\le3|v|/c_0$. It remains to check that $v_\ell\in C_\ell$. To that end, we write $w=a\xi^\ell+w^\perp$ with $w^\perp$ orthogonal to $\xi^\ell$. By the Cauchy--Schwarz inequality we have $\sigma_L|w^\perp|-c_0a\le|w|<c_0$; that is, $c_0(1+a)>\sigma_L|w^\perp|$. Since $1+a>0$ and $c_0^2=1-\sigma_L^2$, this inequality is equivalent to $(1+a)^2>\sigma_L^2\big((1+a)^2+|w^\perp|^2\big)$; that is, to $\langle\xi^\ell+w,\xi^\ell\rangle>\sigma_L|\xi^\ell+w|$, which proves the claim.

{\em Step $3$.} We now prove that (a) and (b) hold in the cylinder $G^{\tilde M,L\tilde M}(\tilde q, \tilde x)$ with respect to the direction $\tilde q$. Note that this cylinder is contained in $\overline B_{\tilde M/c_0}(\tilde x)\subset B$.

In order to prove (a), let $x'\in G^{\tilde M,L\tilde M}(\tilde q, \tilde x)$ and $x''\in G^{\tilde M,L\tilde M}(\tilde q, \tilde x)\cap\partial K$ be such that
$
\langle x'-x'',\tilde q\rangle> \sigma_L|x'-x''|.
$
We apply Step 2 to $v=x'-x''$, and define $p_0=x''$ and $p_m=p_{m-1}+\beta_mv_m$ for $m\in\{1,\ldots,N\}$, so that $p_N=x'$. Since $|v|\le2\tilde M/c_0$, for all $m$ we have
$$
|p_m-\tilde x|\le|x''-\tilde x|+\sum_{\ell=1}^N\beta_\ell|v_\ell|\le\frac{\tilde M}{c_0}+\frac{6\tilde M}{c_0^2}\le\frac{7\tilde M}{c_0^2}=7(1+L^2)\tilde M,
$$
so that $p_m\in B$. Since $p_1-x''=\beta_1v_1\in C_1$, the first implication in \eqref{cones} gives $p_1\not\in K$. Applying Step 1 iteratively, we obtain that $p_m\not\in K$ for all $m\in\{1,\ldots,N\}$; in particular, $x'=p_N\not\in K$.

In order to prove (b), let $x'$ and $x''$ be as above, with $\langle x'-x'',\tilde q\rangle<- \sigma_L|x'-x''|$, and suppose by contradiction that $x'\not\in K$. We apply Step 2 to $v=x''-x'$, and define $p_0=x'$ and $p_m=p_{m-1}+\beta_mv_m$ for $m\in\{1,\ldots,N\}$, so that $p_N=x''$. As above, $p_m\in B$ for all $m$, and applying Step 1 iteratively we obtain $x''=p_N\not\in K$, which contradicts the fact that $x''\in\partial K\subset K$.

Since $\tilde x\in\partial K$, properties (a) and (b) are equivalent to the claim.
\end{proof}
   \begin{lemma}
  \label{lemma:smoothvectorfield}
There are constants $\tau_1=\tau_1(d,M)>0$ and
$\tilde M=\tilde M(M,L)>0$ and a Lipschitz unit vector field $q$
on the $\tau_1$-neighbourhood of $\partial K$ such that
$\|\nabla q\|_\infty\le C(d,M,L)$. For every $x\in\partial K$,
the set $K\cap G^{\tilde M,L\tilde M}(q(x),x)$ is the subgraph of
an $L$-Lipschitz function in the coordinates associated with $q(x)$.
  \end{lemma}

  \begin{proof} Let $\delta=\frac1{20d}M$, and for $i\in\mathbb Z^d$ define $Q^\delta_i:=\delta i +2\delta Q$, so that these cubes form an open cover of $\mathbb R^d$. Then we set
  ${\mathcal I}_\delta(K):=\{i\in\mathbb Z^d: Q^\delta_i\cap \partial K\neq\emptyset\}$, and for all $i\in {\mathcal I}_\delta(K)$
  choose $x_i\in Q^\delta_i\cap\partial K$ at which the exterior
unit normal $\nu(x_i)$ exists, and set $\xi_i=\xi(x_i)$. This is
possible since Lipschitz graphs are differentiable almost everywhere.

For every $i\in{\mathcal I}_\delta(K)$, every integer
$5\le k\le M/(3\delta\sqrt d)$ and all $t_j\ge0$, we claim that
\begin{equation}\label{eqwt}
 \Big| \sum_{\{j\in {\mathcal I}_\delta(K): \|i-j\|_\infty\le k\}}t_j\xi_j\Big|\ge c_0\sum_{\{j\in {\mathcal I}_\delta(K): \|i-j\|_\infty\le k\}}t_j.
\end{equation}
 This is a consequence of the fact that, under our choice of $k$, we have $|x_i-x_j
|<M/2$, so that  the points $x_j$ belong to $G^{M,LM}(\xi_i,x_i)$, and $\partial K$ is described as a graph of an $L$-Lipschitz function in both coordinate systems in the intersection $G^{M,LM}(\xi_i,x_i)\cap G^{M,LM}(\xi_j,x_j)$. Then, we have $\langle \xi_j,\nu(x_i)\rangle\ge c_0$, which gives \eqref{eqwt}.

We construct a partition of unity $\{\varphi_i\}_{i\in\mathbb Z^d}$ on $\mathbb R^d$ as follows. For every $t\in\mathbb R$, let $\rho(t)= \frac1{16}\max\{4-|t/\delta|,0\}$; we note that ${\rm spt}(\rho)=[-4\delta,4\delta]$ and that $\sum_{n\in\mathbb Z}\rho(t+\delta n)=1$. Then for every $i\in\mathbb Z^d$ we define
$$
\varphi_i(x)=\prod_{k=1}^d \rho(x_k-\delta {i_k}),
$$
so that ${\rm spt}(\varphi_i)=i\delta +8\delta \overline Q$,  and
\begin{eqnarray*}
\sum_{i\in \mathbb Z^d}\varphi_i(x)=\sum_{i\in \mathbb Z^d}\prod_{k=1}^d \rho(x_k-\delta {i_k})
=
\sum_{i_1\in \mathbb Z}\rho(x_1-\delta {i_1})\cdots \sum_{i_d\in \mathbb Z}\rho(x_d-\delta {i_d})
=1.
\end{eqnarray*}
Note that $\varphi_i(x)=\varphi_0(x-\delta i)$, with $ \inf\limits_{x\in 6\delta Q}\varphi_0(x)=(16)^{-d}>0$.

We define
 $$
 \widehat q(x)= \sum_{j\in{\mathcal I}_\delta(K)}\varphi_j(x)\xi_j
 $$
 Note that if $x\in  i\delta+3\delta Q$ for some $i\in {\mathcal I}_\delta(K)$ then we have
\begin{equation}\label{sula}
 \widehat q(x)
 = \sum_{\{j\in {\mathcal I}_\delta(K): \|i-j\|_\infty\le k\}}\varphi_j(x)\xi_j,
\end{equation}

since $k\ge5$ and $\varphi_j$ is supported in $j\delta+8\delta\overline Q$.
Applying \eqref{eqwt} with $t_j=\varphi_j(x)$ to \eqref{sula} gives
\begin{equation}\label{lowbou_c}
| \widehat q(x)|\ge c_0\sum_{\{j\in {\mathcal I}_\delta(K): \|i-j\|_\infty\le k\}}\varphi_j(x)\ge \tilde c>0,
 \end{equation}
where  $\tilde c=c_0  16^{-d}$, since $x-\delta i\in 3\delta Q$ so that
$\varphi_i(x)=\varphi_0(x-\delta i)\ge\inf\limits_{6\delta Q}\varphi_0=  16^{-d}$.

 Note that the condition $x\in  i\delta+3\delta Q$ for some $i\in {\mathcal I}_\delta(K)$ is satisfied if dist$(x,\partial K)<\delta$.
 We can then take
$\tau_1=\delta$. Finally, define the unit vector field
$$
q(x)=\frac{\widehat q(x)}{|\widehat q(x)|},
$$
which is Lipschitz continuous in a  $\delta$-neighbourhood of $\partial K$, with $|\nabla q|\le 2|\nabla \widehat q|/|\widehat q|\le C/(\delta\tilde c)$ for a constant $C$ depending only on $d$.

We now apply Lemma~\ref{l_addbya3} to the normalized field.

 Fix $x\in\partial K$ and consider all indices $j\in \mathcal{I}_\delta(K)$ for which $\varphi_j(x)>0$ and enumerate
 these indices as $j_1,\,j_2,\ldots, j_{N(x)}$. We let $\alpha_{\ell}=\varphi_{j_\ell}(x)$, $\xi^\ell=\xi_{j_\ell}$, and $\hat x_\ell=x_{j_\ell}$ for
 $\ell=1,\ldots, N(x)$, so that $\tilde\xi=\widehat q(x)$ and $\tilde q=q(x)$. Condition 1 holds by the choice of $\xi_j$, and condition 2 follows from \eqref{eqwt}, applied with $t_j=\varphi_j(x)$ and with $i\in \mathcal{I}_\delta(K)$ such that $x\in i\delta+3\delta Q$, taking \eqref{sula} into account. Moreover, if $\varphi_{j_\ell}(x)>0$ then $|x-x_{j_\ell}|\le 5\delta\sqrt d\le M/4$, and the cylinder $G^{M,LM}(\xi^\ell,x_{j_\ell})$ contains the open ball of centre $x_{j_\ell}$ and radius $M$. Hence, condition 3 is satisfied with $\tilde x=x$ if we choose $\tilde M=\frac {M}{10(1+L^2)}$. By Lemma~\ref{l_addbya3}, in the cylinder $ G^{\tilde M, L\tilde M}( q(x),x)$ the set $K\cap G^{\tilde M, L\tilde M}( q(x),x)$ is the subgraph of a Lipschitz function
 with Lipschitz constant $L$. \end{proof}

After decreasing $\tau_1$, a Lipschitz cutoff extends $q$ to all of $\mathbb R^d$ with $\|q\|_\infty=1$ and a uniform Lipschitz bound. From now on take $K=E$.

The flow corresponding to the vector field $q$ is then defined as $\Phi(x,t)$, where $\frac{\partial\Phi}{\partial t}=q(\Phi)$ and $\Phi(x,0)=x$, and $\Phi$ is locally Lipschitz continuous in $\mathbb R^{d+1}$.

With fixed $\tau>0$ such that dist$(\Phi(x,t),\partial E)<\tau_1$ for all $x\in\partial E$ and $|t|<\tau$, we define

\begin{equation}\label{AAstar}
A=\{\Phi(x,t): x\in\partial E, t\in (0,\tau)\},\qquad A^\star=\{\Phi(x,t): x\in\partial E, t\in (-\tau,0)\}.
\end{equation}
Since $|q|\le1$, this requirement is satisfied if $\tau\le\tau_1$. We also assume that
\begin{equation}\label{tau-cond}
2\tau\le\tilde M,\qquad \tau\|\nabla q\|_\infty<c_0=\frac1{\sqrt{1+L^2}},\qquad \tau<\frac{C_2}4,
\end{equation}
where $\tilde M$ is given by Lemma~\ref{lemma:smoothvectorfield} with $K=E$, and $C_2$ is the constant in (E3). Then, for $x\in\partial E$ and $0<|t|<2\tau$ we have $|\Phi(x,t)-x-tq(x)|\le\frac12\|\nabla q\|_\infty t^2<c_0|t|$, so that $\Phi(x,t)-x=t(q(x)+e)$ with $|e|<c_0$. By the computation in Step 2 of the proof of Lemma~\ref{l_addbya3}, this implies that $\langle\Phi(x,t)-x,q(x)\rangle>\sigma_L|\Phi(x,t)-x|$ if $t>0$, and $\langle\Phi(x,t)-x,q(x)\rangle<-\sigma_L|\Phi(x,t)-x|$ if $t<0$. Since $|\Phi(x,t)-x|\le|t|<\tilde M$, properties (a) and (b) in the cylinder $G^{\tilde M,L\tilde M}(q(x),x)$ give $\Phi(x,t)\not\in E$ for $t\in(0,2\tau)$ and $\Phi(x,t)\in E$ for $t\in(-2\tau,0)$. In particular, $A\subset\mathbb R^d\setminus E$, $A^\star\subset E$, and the map $(x,t)\mapsto\Phi(x,t)$ is injective on $\partial E\times(-\tau,\tau)$, since if $\Phi(x,t)=\Phi(x',t')$ with $x,x'\in\partial E$ and $t<t'$ then $x=\Phi(x',t'-t)\not\in E$.
For $p\in\partial E$ and $|t|\le\tau$ the cones in the chart at $p$
give $\operatorname{dist}(p+tq(p),\partial E)\ge c_0|t|$. Indeed, boundary
points in the chart lie outside both open cones, and points outside
the chart are at distance at least $\tilde M-|t|$ from $p+tq(p)$.
Hence
\begin{equation}\label{transverse}
 {\rm dist}(\Phi(p,t),\partial E)
 \ge c_0|t|-\tfrac12\|\nabla q\|_\infty t^2\ge c_0|t|/2 .
\end{equation}
By invariance of domain in boundary charts the image of
$\partial E\times(-\tau,\tau)$ is open. Its boundary is contained
in the two faces at times $\pm\tau$, since any converging sequence
of image points has bounded starting points and hence a subsequence
with converging initial points and times. Thus the image contains
the entire neighbourhood of width $c_0\tau/2$ of $\partial E$.

\begin{lemma}\label{lemmaR}
There exists a bi-Lipschitz map $\mathcal R: A\to A^\star$ such that
$$
\frac1C|\mathcal{R}(\xi')-\mathcal{R}(\xi'')|\leq |\xi'-\xi''|\leq C|\mathcal{R}(\xi')-\mathcal{R}(\xi'')|
$$
for some constant $C$ depending on the parameters defining the uniform Lipschitz property of $E$, but not on the specific $E$.
\end{lemma}

\begin{proof}
Define $\mathcal R(\Phi(p,t))=\Phi(p,-t)$ for $p\in\partial E$
and $0<t<\tau$. For $\eta,\eta'\in A^\star$ let $t,t'\in(0,\tau)$
be their respective hitting times on $\partial E$. Put
$C_q=\exp(2\tau\|\nabla q\|_\infty)$. By \eqref{transverse} applied
at $\Phi(\eta',t')$ for time $t-t'$ and by the flow estimate,
\[
 \tfrac12 c_0|t-t'|\le {\rm dist}(\Phi(\eta',t),\partial E)
 \le|\Phi(\eta',t)-\Phi(\eta,t)|\le C_q|\eta'-\eta|.
\]
Since $\mathcal R^{-1}(\eta)=\Phi(\eta,2t)$ and $|q|\le1$,
\[
 |\mathcal R^{-1}(\eta)-\mathcal R^{-1}(\eta')|
 \le C_q|\eta-\eta'|+2|t-t'|
 \le C_q(1+4/c_0)|\eta-\eta'|.
\]
Reversing time gives the same estimate for $\mathcal R$.

\end{proof}

\begin{proposition}[Extension property]\label{ext-prop}
Let  $E$ satisfy properties {\rm(E1)--(E4)}.
Then there exists a linear operator $T:H^{\alpha/2}(\mathbb R^d
\setminus E)\to H^{\alpha/2}(\mathbb R^d)$
such that

{\rm (H1)} (extension property) $Tu(x)= u(x)$ for a.e.\ $x\in \mathbb R^d\setminus E$,

{\rm (H2)}  (estimate on the $H^{\alpha/2}$-seminorm)
\begin{equation}\label{H2}
\int_{\mathbb R^d\times \mathbb R^d}\frac{|Tu(x)-Tu(y)|^2}{|x-y|^{d+\alpha}}\dxy
\le C\int_{(\mathbb R^d\setminus E)\times (\mathbb R^d\setminus E)} \frac{|u(x)-u(y)|^2}{|x-y|^{d+\alpha}}\dxy,
\end{equation}

{\rm (H3)}  (estimate on the $L^2$-norm)\begin{equation}\label{H3}
\int_{\mathbb R^d} |Tu(x)|^2\dx\le C\int_{\mathbb R^d\setminus E} |u(x)|^2\dx.
\end{equation}
\end{proposition}

\begin{proof}

Let  $\tau$, $A$, and $A^\star$ be as in \eqref{AAstar}, and let $\mathcal R$ be defined by Lemma~\ref{lemmaR}.
For all $j$ we define $A^\star_j= A^\star\cap E_j$ and $A_j=\mathcal R^{-1}(A^\star_j)$.
It is also useful to note that there exists $\kappa>0$ such that
\begin{equation}\label{reflection}
|x-y|\le \kappa|\mathcal{R} x-y|
\end{equation}
for $x\in A_j$ and $y\notin E_j$. Indeed, writing $x=\Phi(p,t)$,
\eqref{transverse} gives $|x-\mathcal Rx|\le2t\le
4\,{\rm dist}(\mathcal Rx,\partial E_j)/c_0$.
The triangle inequality gives \eqref{reflection} with $\kappa=1+4/c_0$.

We refer to $\mathcal R$ as the \emph{reflection} and write
$\xi_{\mathcal{R}}=\mathcal{R}^{-1}(\xi)$ for $\xi\in\bigcup_j A^\star_j$.

\def\K{K}
 We set
$$
 \bar u_j=\frac1{|A^\star_j|}\int_{A^\star_j}u(\xi_{\mathcal{R}})\,d\xi.
$$
Set $\tau_0=c_0\tau/4$. Choose a Lipschitz function $\zeta$ of
$\operatorname{dist}(x,E^c)$, between zero and one, equal to one for distances
at most $\tau_0/2$ and zero for distances at least $\tau_0$.
By the collar estimate following \eqref{transverse}, $\zeta$ vanishes
on the interior core $K_j={\rm int}(E_j)\setminus A_j^\star$.
Define $v$ almost everywhere by

$$
v(\xi)=\left\{\begin{array}{ll}
u(\xi) & \hbox{if }\xi\in \mathbb R^d\setminus E\\
\zeta(\xi)u(\xi_{\mathcal{R}})+(1-\zeta(\xi))\bar u_j& \hbox{if }\xi\in A_j^\star \\
\bar u_j& \hbox{if }\xi\in K_j.
\end{array}
\right.
$$
We prove that estimates \eqref{H2} and \eqref{H3} hold with $Tu=v$.

The collar volumes $|A_j^\star|$ have a uniform positive lower bound.
Indeed, near any boundary point of $E_j$ a fixed smaller interior cone
lies in the collar by (E3), (E4) and the uniform width proved above.
Also $|E_j|\le C$ and $\operatorname{diam}(A_j)\le C_1+2\tau$. The collars $A_j$
are disjoint. By Jensen's inequality and the bi-Lipschitz change of
variables,
\[
 |E_j||\bar u_j|^2+\int_{A_j^\star}|u(x_{\mathcal R})|^2\dx
 \le C\int_{A_j}|u|^2\dx .
\]
Summing proves \eqref{H3}. We now estimate the seminorm.

\medskip\noindent\emph{Pairs in the same inclusion.}
For $x,y\in A_j^\star$ we have
\[
 |v(x)-v(y)|\le |u(x_{\mathcal R})-u(y_{\mathcal R})|
 +{\rm Lip}(\zeta)|x-y|\,|u(y_{\mathcal R})-\bar u_j|.
\]
For $x\in K_j$, $y\in A_j^\star$ the second term alone suffices.
Core--core pairs contribute zero. Using the bi-Lipschitz reflection and
the integrability of $|z|^{2-d-\alpha}$ on bounded balls gives
\[
 [v]_{E_j}^2\le C[u]_{A_j}^2+
 C\int_{A_j^\star}|u(y_{\mathcal R})-\bar u_j|^2\dy
 \le C'[u]_{A_j}^2 .
\]
The last step follows by Jensen's inequality, change of variables
and the uniform bounds on the diameter and collar volume.

\medskip\noindent\emph{Pairs in distinct inclusions.}
For $x\in{\rm int}(E_j)$ write $v(x)=\int_{A_j}u(\xi)\,d\nu_x(\xi)$,
where $\nu_x$ is the convex combination, with weights $\zeta(x)$
and $1-\zeta(x)$, of the point mass at $x_{\mathcal R}$ and the
image under $\mathcal R^{-1}$ of normalized volume on $A_j^\star$.
In the core only the second measure is used. For every nonnegative
measurable $g$,
\begin{equation}\label{average}
 \int_{E_j}\int_{A_j}g(\xi)\,d\nu_x(\xi)\dx
 \le C\left(1+\frac{|E_j|}{|A_j^\star|}\right)\int_{A_j}g(\xi)\,d\xi
 \le C'\int_{A_j}g(\xi)\,d\xi .
\end{equation}
For $j\ne k$, $x\in E_j$, $y\in E_k$, $\xi\in A_j$ and $\eta\in A_k$,
\[
 |\xi-\eta|\le|x-y|+2(C_1+2\tau)
 \le (1+2(C_1+2\tau)/C_2)|x-y|.
\]
Jensen's inequality for $\nu_x\otimes\nu_y$ and two applications of
\eqref{average} therefore yield
\[
 J_{E_j\times E_k}(v)\le C J_{A_j\times A_k}(u).
\]
Summing over all ordered pairs, including the preceding diagonal
estimate, bounds $[v]_E^2$ by $C[u]_{E^c}^2$.

\medskip\noindent\emph{Pairs across the boundary.}
For a.e.\ $x\in E_j$ and $y\in E^c$ one has
$|\xi-y|\le C|x-y|$ for $\nu_x$-almost every $\xi$.
For the reflected point this is \eqref{reflection}.
The average has positive weight only if $|x-y|\ge\tau_0/2$, in which
case $|\xi-y|\le |x-y|+C_1+2\tau$ suffices.
Jensen's inequality and \eqref{average} give
\[
 J_{E_j\times E^c}(v)\le C J_{A_j\times E^c}(u).
\]
Summing over $j$, using symmetry and adding the unchanged contribution
on $E^c\times E^c$ proves \eqref{H2}.
\end{proof}

\begin{remark}\label{ext-ep}\rm
Scaling gives $T_\e u(x)=T(u(\e\,\cdot))(x/\e)$, with the same
constants in (H2)--(H3). The construction takes convex averages of
values at distance at most $(C_1+2\tau)\e$ from $x$.

\end{remark}

\medskip\noindent
{\bf Acknowledgements.}
 Andrea Braides acknowledges support from the Excellence Project MatMod@TOV (Grant Agreement No.~CUP\_E83C23000330006) of the
Department of Mathematics of the University of Rome Tor Vergata.

\end{document}